\documentclass[11pt,a4paper]{amsart}
\usepackage{amsmath,amssymb,mathtools,microtype}
\usepackage[textwidth=145mm,textheight=231mm,centering]{geometry}
\usepackage{xcolor}
\usepackage[colorlinks=true,linkcolor=blue!45!black,citecolor=blue!45!black,urlcolor=blue!45!black]{hyperref}
\hypersetup{pdftitle={Ulam stability characterizes nuclearity for C*-algebras},pdfauthor={Jean Roydor}}
\newtheorem{mainthm}{Theorem}

\newtheorem{maincor}[mainthm]{Corollary}
\newtheorem{lemma}{Lemma}[section]
\newtheorem{proposition}[lemma]{Proposition}
\newtheorem{corollary}[lemma]{Corollary}
\theoremstyle{definition}
\newtheorem*{definition}{Definition}
\theoremstyle{remark}
\newtheorem*{remark}{Remark}
\numberwithin{equation}{section}
\newcommand{\Z}{\mathbb Z}
\newcommand{\vnt}{\mathbin{\overline\otimes}}
\allowdisplaybreaks[1]
\title[Ulam stability and nuclearity]{Ulam stability characterizes nuclearity for $C^*$-algebras}
\author{Jean Roydor}
\address{Institut de Math\'ematiques de Jussieu, Sorbonne Universit\'e}
\email{jroydor@imj-prg.fr}
\date{}
\begin{document}
\begin{abstract}
We prove that a $C^*$-algebra is Ulam stable with respect to von Neumann
algebras if and only if it is nuclear. This is the $C^*$-algebraic analogue
of the characterization of amenability by strong Ulam stability for countable
discrete groups. For nuclear $C^*$-algebras, we show that approximate $*$-homomorphisms
almost preserve convex combinations in order to approximate them by linear maps. For each nonnuclear
$C^*$-algebra $A$, we obtain a measure equivalence embedding of the free group
factor $L(\mathbb F_\infty)$ into $A^{**}$. Using this embedding and the
failure of the local lifting property for $C^*(\mathbb F_2\times\mathbb F_2)$,
we construct almost multiplicative complete contractions from $A$ into a
semifinite factor that witness instability. \end{abstract}
\maketitle

\section{Introduction}

Ulam stability asks whether maps approximately preserving a given structure
are uniformly close to maps preserving it exactly. For discrete groups,
strong Ulam stability concerns approximate unitary representations on Hilbert
spaces. For countable discrete groups this property
characterizes amenability \cite[Theorem~1.1]{GroupUlam}. Building on Farah's
finite-dimensional stability theorem \cite[Theorem~5.1]{FarahCalkin},
McKenney and Vignati formulated Ulam stability for pairs of classes of
$C^*$-algebras \cite[Definition~1.6]{MV}. We use their
contractive normalization \cite[Remark~1.3]{MV}.

For a normed space $E$, write $E_1=\{x\in E:\|x\|\le1\}$.
Let $A$ be a $C^*$-algebra and $M$ a von Neumann algebra. Following
McKenney--Vignati \cite{MV} and Alekseev--Farah--Thom \cite{AFT}, for
$\delta\ge0$ we call a map $\phi:A\to M$ a
\emph{$\delta$-$*$-homomorphism} if $\phi(A_1)\subset M_1$ and,
for all $a,b\in A_1$ and $\lambda\in\mathbb C$ with $|\lambda|\le1$,
\[
\begin{aligned}
 \|\phi(a+b)-\phi(a)-\phi(b)\|&\le\delta,&
 \|\phi(ab)-\phi(a)\phi(b)\|&\le\delta,\\
 \|\phi(\lambda a)-\lambda\phi(a)\|&\le\delta,&
 \|\phi(a^*)-\phi(a)^*\|&\le\delta .
\end{aligned}
\]
We say that $A$ is \emph{Ulam stable with respect to von Neumann
algebras} if for every $\varepsilon>0$ there is $\delta>0$ such that for every
von Neumann algebra $M$ and every $\delta$-$*$-homomorphism $\phi:A\to M$,
there exists a $*$-homomorphism $\pi:A\to M$ satisfying
\[
 \sup_{a\in A_1}\|\phi(a)-\pi(a)\|\le\varepsilon.
\]

McKenney and Vignati proved Ulam stability for unital AF algebras with
von Neumann algebra targets \cite[Corollary~2.2]{MV}. 
Alekseev, Farah and Thom \cite{AFT} developed the theory further for classes
of nuclear $C^*$-algebras. They ask whether stability extends to other classes
of nuclear $C^*$-algebras and whether any $C^*$-algebra fails to be Ulam
stable with respect to von Neumann algebras. Our main result is an overarching and definitive answer to these questions concerning Ulam stability with respect to the class of von Neumann algebras.
\begin{mainthm}\label{thm:nuclearity}
A $C^*$-algebra is Ulam stable with respect to von Neumann algebras
if and only if it is nuclear.
\end{mainthm}
For a unital $C^*$-algebra $B$, write $\mathcal U(B)$ for its unitary
group. For a Hilbert space $H$, write $\mathbb B(H)$ for the algebra of
bounded operators on $H$ and put $\mathcal U(H)=\mathcal U(\mathbb B(H))$.
Recall that a discrete group $G$ is \emph{strongly Ulam stable} if for every
$\varepsilon>0$ there is a $\delta>0$ such that, for every complex Hilbert
space $H$, each map $u:G\to\mathcal U(H)$ satisfying
\[
 \sup_{g,h\in G}\|u(gh)-u(g)u(h)\|\le\delta
\]
admits a unitary representation $\pi:G\to\mathcal U(H)$ with
$\sup_{g\in G}\|u(g)-\pi(g)\|\le\varepsilon$.

Combining Theorem~\ref{thm:nuclearity} with the amenability criteria
\cite[Theorem~1.1]{GroupUlam} and \cite[Theorem~4.2]{Lance}, we immediately
obtain the following corollary.

\begin{maincor}\label{cor:group-stability}
A countable discrete group $G$ is strongly Ulam stable if and only if its
reduced group $C^*$-algebra $C_r^*(G)$ or its full group
$C^*$-algebra $C^*(G)$ is Ulam stable with respect to von Neumann algebras.
\end{maincor}

Drawing on our earlier work on perturbation problems
\cite{RoydorNear,RoydorInjective}, we first approximate the given map on a
nuclear $C^*$-algebra by a linear contraction. Johnson's perturbation theorem
\cite{Johnson} then gives a $*$-homomorphic correction.
Lemma~\ref{lem:bounded-divergence} gives a uniformly bounded decomposition of
mean-zero functions. We use it in Lemma~\ref{prop:uniform-jensen} to control
the error on convex combinations independently of the number of terms.
In Section~\ref{sec:order-zero}, the nuclear approximations of Hirshberg,
Kirchberg and White \cite{HKW} give return maps that are convex combinations
of order zero maps. We correct the compositions with the associated cone
homomorphisms and use Lemma~\ref{prop:uniform-jensen} to assemble the
corrections into an almost multiplicative linear complete contraction.
The correction modulus is uniform over all nuclear $C^*$-algebras $A$ and
all von Neumann algebras $M$.

For the converse implication, the first step is to construct quasi-representations $f_n$ of $\mathbb F_\infty\times\mathbb F_\infty$
(Proposition~\ref{prop:robust-symbol}) which stay uniformly far from unitary
representations even after dilation (we call them super-unstable). This construction uses the recent result of the failure of
the local lifting property of $C^*(\mathbb F_2\times\mathbb F_2)$
\cite[Corollary~B]{RoydorLLP}. The second step is to exploit nonnuclearity. If $A$ is nonnuclear, its bidual $A^{**}$
is noninjective \cite{ChoiEffros}, and in Proposition~\ref{prop:bernoulli} we
adapt the construction of Berendschot and Vaes \cite{BV} to obtain a measure
equivalence embedding of $L(\mathbb F_\infty)$ into $A^{**}$ via a Bernoulli
cocycle (here $L(G)$ denotes the von Neumann algebra of a discrete group $G$).
Lemma~\ref{lem:block-multiplier} uses a Schur multiplier with coefficients
from $f_n$ to construct almost multiplicative maps on $A^{**}$ with values in
a commutant. For all sufficiently large $n$, a sufficiently close
$*$-homomorphism into this commutant would yield a unitary representation
ruled out by Corollary~\ref{cor:pullback-obstruction}. Restricting the maps
to $A$ gives the obstruction to Ulam stability. For every separable nonnuclear
$C^*$-algebra $A$, one may take as target the fixed semifinite factor
$ N_0=L(\mathbb Z\wr\mathbb F_\infty)\vnt\mathbb B(\ell_2)$.


\section{Ulam stability of nuclear \texorpdfstring{$C^*$}{C*}-algebras}\label{sec:nuclear}

\subsection{Almost preserving convex combinations}

Fix a finite symmetric generating set \(\mathcal S\subset\mathrm{SL}_3(\Z)\).
For each prime \(p\), equip \(X_p=\mathrm{SL}_3(\Z/p\Z)\) with counting measure.
Let \(E\) be a normed vector space. For \(f:X_p\to E\) and \(g,x\in X_p\), set
\[
 Pf=\frac{1}{|X_p|}\sum_{y\in X_p}f(y),\qquad
 (g\cdot f)(x)=f(g^{-1}x).
\]
We identify \(Pf\) with the corresponding constant function on \(X_p\). For \(s\in\mathcal S\),
we let \(s\) act on \(X_p\) through its reduction modulo \(p\).
There is a constant \(\lambda_{\mathcal S}>0\), independent of \(p\), such that
for every Hilbert space \(H\),
\begin{equation}\label{eq:jensen-hilbert-gap}
 \lambda_{\mathcal S}\|f-P f\|_2^2\leq\sum_{s\in \mathcal S}\|f-s\cdot f\|_2^2
 \qquad(f\in\ell_2(X_p,H)).
\end{equation}
This follows from the scalar spectral gap for these finite quotients by
tensoring with the identity on \(H\) \cite[Section~6.1, Example~6.1.11]{BHV}.

\begin{lemma}\label{lem:bounded-divergence}
There is a constant \(\gamma\geq1\) such that, for every prime \(p\),
every \(C^*\)-algebra \(A\), and every \(f\in\ell_\infty(X_p,A)\)
with \(Pf=0\), there exist \(f_s\in\ell_\infty(X_p,A)\), \(s\in \mathcal S\),
such that
\[
 f=\sum_{s\in \mathcal S}(f_s-s\cdot f_s),
 \qquad \max_{s\in \mathcal S}\|f_s\|_\infty\leq 2\gamma\|f\|_\infty .
\]
\end{lemma}

\begin{proof}
Put \(V=\ell_\infty(X_p,A)\), so \(V^*=\ell_1(X_p,A^*)\).
In the Haagerup realization, \(L_1(A^{**})=A^*\) and \(L_2(A^{**})\) is
the standard Hilbert space of \(A^{**}\). The \(\ell_1\)-Poincar\'e inequality in
\cite[Lemma~2.1(3) and Theorem~4.1(i)]{Mimura}, applied to the Cayley graph
of \(X_p\) using the Mazur map between the unit spheres of
these two spaces, gives, for every \(h:X_p\to A^*\),
\begin{equation}\label{eq:jensen-dual-gap}
 \sum_{x\in X_p}\|h(x)-Ph\|_{A^*}
 \le \gamma\sum_{s\in\mathcal S}\sum_{x\in X_p}
           \|h(x)-h(s^{-1}x)\|_{A^*}.
\end{equation}
For \(Ph=0\), this reads \(\|h\|_1\le \gamma\sum_{s\in\mathcal S}\|h-s\cdot h\|_1\).
Here \(\gamma\ge1\) is uniform in \(p\) and \(A\) because the graphs have bounded
degree and a uniform scalar gap by \eqref{eq:jensen-hilbert-gap}, and the
estimates in \cite{RicardMazur} give moduli of continuity for the Mazur map and
its inverse independent of \(A\).
Let \(V_0=\{f\in V:Pf=0\}\) and define
\(\partial:\ell_\infty(\mathcal S,V)\to V_0\) by
\(\partial((f_s))=\sum_{s\in\mathcal S}(f_s-s\cdot f_s)\).
For \(\varphi\in V_0^*\), put
\(h=\varphi\circ(\mathrm{id}_V-P)\in V^*\). Under the pairing by summation over
\(X_p\), \(P h=0\) and the \(s\)-coordinate of
\(\partial^*\varphi\in\ell_1(\mathcal S,V^*)\) is \(h-s^{-1}\cdot h\).
By \eqref{eq:jensen-dual-gap} and symmetry of \(\mathcal S\),
\(\|\varphi\|\leq\|h\|_1\leq \gamma\|\partial^*\varphi\|\).
By the open mapping theorem in the form stated in \cite[Theorem~4.13]{Rudin},
every nonzero \(f\in V_0\) has a preimage under \(\partial\) of norm less than
\(2\gamma\|f\|_\infty\).
\end{proof}

\begin{lemma}\label{prop:uniform-jensen}
There is a universal constant \(\upsilon>0\) with the following property.
Let \(A\) be a \(C^*\)-algebra, \(E\) a normed space with unit ball \(E_1\), and
\(\phi:A_1\to E_1\) a map. Suppose that for some \(\varepsilon\ge0\),
\[
 \|\phi(a+b)-\phi(a)-\phi(b)\|\leq\varepsilon,\qquad
 \|\phi(ta)-t\phi(a)\|\leq\varepsilon
\]
whenever \(a,b,a+b\in A_1\) for the first inequality and
\(a\in A_1\), \(t\in[-1,1]\) for the second.
Then for every integer \(m\ge1\), every \(a_1,\ldots,a_m\in A_1\) and every
choice of \(t_i\geq0\) with \(\sum_i t_i=1\),
\[
 \left\|\sum_i t_i\phi(a_i)-\phi\!\left(\sum_i t_i a_i\right)\right\|
 \leq \upsilon\varepsilon .
\]
\end{lemma}

\begin{proof}
Fix a prime \(p\). For \(f\in\ell_\infty(X_p,A)_1\), apply Lemma~\ref{lem:bounded-divergence}
to \(f-Pf\) to get \(f_s\in\ell_\infty(X_p,A)\), \(s\in \mathcal S\), with
\[
 f=Pf+\sum_{s\in \mathcal S}(f_s-s\cdot f_s),\qquad \|f_s\|_\infty\le4\gamma .
\]
Set \(\kappa=(1+8\gamma|\mathcal S|)^{-1}\).
For each \(x\in X_p\), the \(2|\mathcal S|+1\) summands of \(\kappa f(x)\) have total norm at most
\(\kappa(\|Pf\|+2\sum_s\|f_s\|_\infty)\le1\). Thus every partial sum lies in \(A_1\).
Applying approximate additivity successively costs at most \(2|\mathcal S|\varepsilon\).
For each of the \(|\mathcal S|\) negative terms, approximate homogeneity at \(-1\) gives
\(\|\phi(-a)+\phi(a)\|\le\varepsilon\) for \(a\in A_1\). Hence
\[
 \left\|\phi(\kappa f(x))-\phi(\kappa Pf)
 -\sum_{s\in\mathcal S}\bigl[\phi(\kappa f_s(x))-\phi(\kappa f_s(s^{-1}x))\bigr]\right\|
 \le 3|\mathcal S|\varepsilon .
\]
For each \(s\), the two terms in brackets have the same average, since
\(x\mapsto s^{-1}x\) permutes \(X_p\). Averaging therefore gives
\(\|P(\phi\circ(\kappa f))-\phi(\kappa Pf)\|\le3|\mathcal S|\varepsilon\).
Applying approximate homogeneity at \(\kappa\) to \(f(x)\) and to \(Pf\), then dividing by \(\kappa\), gives
\[
 \|P(\phi\circ f)-\phi(Pf)\|\le \kappa^{-1}(3|\mathcal S|+2)\varepsilon .
\]
For arbitrary weights put \(n=|X_p|\) and \(k_i=\lfloor nt_i\rfloor\).
Choose \(f:X_p\to A_1\) by setting \(f=a_i\) on disjoint sets of \(k_i\)
points and \(f=r^{-1}\sum_i(nt_i-k_i)a_i\) on the remaining
\(r=n-\sum_i k_i\) points if \(r>0\).
Then \(Pf=\sum_i t_i a_i\), and \(P(\phi\circ f)\)
differs from \(\sum_i t_i\phi(a_i)\) by at most \(2r/n\le 2m/n\).
Letting \(p\to\infty\) gives the result with \(\upsilon=\kappa^{-1}(3|\mathcal S|+2)\).
\end{proof}

\subsection{Linearization by order zero maps}\label{sec:order-zero}
Apart from the previous Lemma~\ref{prop:uniform-jensen}, another ingredient is passing to cones, it allows us to represent the order zero maps below by
\(*\)-homomorphisms. Pisier uses cones similarly to obtain approximately
multiplicative liftings \cite[Lemma~6.1]{PisierCone}.

\begin{proof}[Proof that nuclearity implies Ulam stability]
It suffices to treat unital nuclear \(C^*\)-algebras, since stability passes
uniformly to closed ideals \cite[Theorem~4.1(1)]{AFT} and the unitization
of a nuclear algebra is nuclear. Let \(A\) be unital and nuclear, \(M\)
a von Neumann algebra, and \(\phi:A\to M\) an
\(\varepsilon\)-\(*\)-homomorphism, with \(\varepsilon>0\). For a finite
set \(\mathcal F\subset A_1\) and \(0<\delta<1\), take a finite-dimensional
\(C^*\)-algebra \(F\), a completely positive contraction \(u:A\to F\),
and, for some \(m\in\mathbb N\), completely positive contractions
\(v_j:F\to A\), \(1\le j\le m\), of
order zero. By \cite[Theorem~1.4]{HKW} they can be chosen so that a
convex combination \(v=\sum_{j=1}^m t_jv_j:F\to A\), with \(t_j\ge0\) and \(\sum_j t_j=1\), satisfies
\(\|v(u(a))-a\|<\delta\) for all \(a\in\mathcal F\).

Write \(C_F=C_0((0,1])\otimes_{\min}F\) for the cone over \(F\), and let \(\iota\in C_0((0,1])\)
be the function \(s\mapsto s\). By \cite[Corollary~4.1]{WZOrderZero},
each \(v_j\) has the form \(v_j(x)=\vartheta_j(\iota\otimes x)\),
\(x\in F\), for a \(*\)-homomorphism \(\vartheta_j:C_F\to A\).
The cones \(C_F\) have a common stability modulus
\(h:(0,\infty)\to[0,\infty)\), with \(h(\varepsilon)\to0\) as
\(\varepsilon\downarrow0\), by \cite[Corollary~5.1]{AFT}.
Thus \(\phi\circ\vartheta_j\) is within \(h(\varepsilon)\) on
\((C_F)_1\) of a \(*\)-homomorphism \(\rho_j:C_F\to M\).
Define the completely positive contraction \(L_{\mathcal F,\delta}:A\to M\)
by \(L_{\mathcal F,\delta}(a)=\sum_jt_j\rho_j(\iota\otimes u(a))\).
Lemma~\ref{prop:uniform-jensen} gives
\[
 \|L_{\mathcal F,\delta}(a)-\phi(v(u(a)))\|
 \le h(\varepsilon)+\upsilon\varepsilon\qquad(a\in A_1).
\]
Approximate additivity and homogeneity give
\(\|\phi(a)-\phi(b)\|\le\|a-b\|+2\varepsilon\) for \(a,b\in A_1\)
with \(\|a-b\|\le1\). Thus
\(\|L_{\mathcal F,\delta}(a)-\phi(a)\|\le\delta+\eta(\varepsilon)\)
for every \(a\in\mathcal F\), where
\(\eta(\varepsilon)=h(\varepsilon)+(\upsilon+2)\varepsilon\).

The completely positive contractions \(A\to M\) form a compact set for
pointwise weak$^*$ convergence. As \(\mathcal F\) increases and
\(\delta\downarrow0\), any cluster point \(T:A\to M\) of
\((L_{\mathcal F,\delta})\) satisfies
\(\sup_{a\in A_1}\|T(a)-\phi(a)\|\le\eta(\varepsilon)\) by lower
semicontinuity. Its multiplicative defect is therefore at most
\(\varepsilon+3\eta(\varepsilon)\). By \cite[Theorem~7.2]{Johnson}, in the form stated in
\cite[Theorem~2.4]{MV}, there is a \(*\)-homomorphism \(\rho:A\to M\) such that
\(\|T-\rho\|\le K_0\sqrt{\varepsilon+3\eta(\varepsilon)}\), in operator norm, where \(K_0>0\)
is absolute. Hence \(\sup_{a\in A_1}\|\phi(a)-\rho(a)\|\le
\eta(\varepsilon)+K_0\sqrt{\varepsilon+3\eta(\varepsilon)}\), which tends to
zero uniformly in \(A\) and \(M\).
\end{proof}
\section{The obstruction for nonnuclear algebras}\label{sec:nonnuclear}
For every nonnuclear $C^*$-algebra $A$ we construct a semifinite factor $N$
and adjoint-preserving complete contractions $T_n:A\to N$, $n\ge1$, such that
\[
 \sup_{a,b\in A_1}\|T_n(ab)-T_n(a)T_n(b)\|\longrightarrow0,
 \qquad \liminf_{n\to\infty}\inf_{\rho:A\to N\ *\text{-hom.}}\|T_n-\rho\|>0 .
\]

\subsection{Super-unstable quasi-representations}\label{sec:robust-symbol}
We construct quasi-representations of $\mathbb F_\infty\times\mathbb F_\infty$
whose distance from unitary representations remains bounded away from zero
after any isometric embedding of the underlying Hilbert space, in the sense
of Proposition~\ref{prop:robust-symbol}.

Let $s_{i,j}$, $i\in\{1,2\}$, $j\ge1$, freely generate $\mathbb F_\infty$.
Let $\chi:\mathbb F_\infty\to\mathbb F_2$ send $s_{i,j}$ to the $i$-th free
generator of $\mathbb F_2$. Put
$L=\ell_2(\mathbb F_\infty)$ with canonical basis $(\delta_x)_{x\in\mathbb F_\infty}$.
We write $e$ for the identity in any free group.

On the Cayley tree of $\mathbb F_\infty$ rooted at $e$, let $d(x,y)$ be the
graph distance and let $p(x)$ be the parent of $x\ne e$.
For $0<r<1$, define vectors in $L$ by
\[
 \zeta_e=\delta_e,\qquad \zeta_x=r\zeta_{p(x)}+(1-r^2)^{1/2}\delta_x\quad(x\ne e).
\]
They span a dense subspace and satisfy $\langle\zeta_x,\zeta_y\rangle=r^{d(x,y)}$.
Thus $\pi_r(g)\zeta_x=\zeta_{gx}$ defines the Pytlik--Szwarc unitary
representation $\pi_r:\mathbb F_\infty\to\mathcal U(L)$ \cite[Section~2.3, (5)]{PS}.
Let $\lambda:\mathbb F_\infty\to\mathcal U(L)$ be the left regular representation.
For each $g\in\mathbb F_\infty$, the operator $T_g=\pi_r(g)\lambda(g)^*$ is
the identity off the geodesic $[e,g]$, and the matrix formula in
\cite[Section~2.3, (3)]{PS} gives
\[
 |\langle T_g\delta_y,\delta_x\rangle|\le r^{d(x,y)}
 \qquad(x,y\in[e,g]).
\]

\begin{lemma}\label{lem:tree-expansion}
Fix $0<r<1/3$.
Then there are maps $\Theta_w:\mathbb F_\infty\to\mathbb B(L)$, $w\in\mathbb F_2$,
with $m_w=\sup_{g\in\mathbb F_\infty}\|\Theta_w(g)\|$ and
$\sum_{w\in\mathbb F_2}m_w<\infty$, such that the following holds.
For every Hilbert space $H$ and every pair $U=(U_1,U_2)\in\mathcal U(H)^2$,
let $U(w)$ denote the value at $w\in\mathbb F_2$ of the representation determined by $U$.
Then the formula
\begin{equation}\label{eq:tree-fourier}
 \pi_U(g)=\sum_{w\in\mathbb F_2}\Theta_w(g)\otimes U(w)
 \qquad(g\in\mathbb F_\infty)
\end{equation}
defines a unitary representation $\pi_U:\mathbb F_\infty\to\mathcal U(L\otimes H)$.
For $i\in\{1,2\}$, $j\ge1$, $s\in\{s_{i,j},s_{i,j}^{-1}\}$ and $v\in H$,
\begin{equation}\label{eq:tree-gen-average}
 \pi_U(s)(\delta_{e}\otimes v)
    =r\delta_{e}\otimes U(\chi(s))v+(1-r^2)^{1/2}\delta_s\otimes v .
\end{equation}
\end{lemma}
\begin{proof}
Let $D_U\in\mathcal U(L\otimes H)$ be the diagonal change of coordinates
in Fell's absorption principle for $\lambda$, given by
\[
 D_U(\delta_x\otimes v)=\delta_x\otimes U(\chi(x))v
 \qquad(x\in\mathbb F_\infty,\ v\in H).
\]
Indeed, $U(\chi(gx))=U(\chi(g))U(\chi(x))$ gives
$D_U^*(\lambda(g)\otimes U(\chi(g)))D_U=\lambda(g)\otimes1_H$, where $1_H$ is the identity on $H$.

We apply the same change of coordinates to $\pi_r$ (instead of $\lambda$), setting
\[
 \pi_U(g)=D_U^*\bigl(\pi_r(g)\otimes U(\chi(g))\bigr)D_U
 \qquad(g\in\mathbb F_\infty).
\]
By the recursion above, $\pi_r(s)\delta_{e}=r\delta_{e}+(1-r^2)^{1/2}\delta_s$ for
each such $s$. On conjugating, the root component retains the factor
$U(\chi(s))$ and the component at $s$ acquires the identity,
giving \eqref{eq:tree-gen-average}.

Fix $g\in\mathbb F_\infty$.
Since $\lambda(g)^*\delta_y=\delta_{g^{-1}y}$, the $(x,y)$ block of
$\pi_U(g)(\lambda(g)^*\otimes1_H)$ equals
$\langle T_g\delta_y,\delta_x\rangle\,U(\chi(x^{-1}y))$.
For $w\in\mathbb F_2$, define $\Theta_w(g)=C_w(g)\lambda(g)$, where
the matrix entries of $C_w(g)\in\mathbb B(L)$ are given, for $x,y\in\mathbb F_\infty$, by
\[
 \langle C_w(g)\delta_y,\delta_x\rangle=
 \begin{cases}
 \langle T_g\delta_y,\delta_x\rangle,&\chi(x^{-1}y)=w,\\
 0,&\text{otherwise}.
 \end{cases}
\]

If $\chi(x^{-1}y)=w$, then
$d(x,y)\ge |w|$, the reduced word length of $w$. In each row or column on
the geodesic there are at most two vertices at each distance $k$, so the
sum of the absolute values is at most $2\sum_{k\ge|w|}r^k$. Off the
geodesic only $w=e$ contributes. Since $\|\Theta_w(g)\|=\|C_w(g)\|$,
the Schur test gives $m_w\le 2r^{|w|}/(1-r)$ for $w\ne e$, and
$m_{e}\le 1+2/(1-r)$. There are $4\cdot3^{k-1}$ words of length
$k\ge1$, so $3r<1$ gives $\sum_w m_w<\infty$. Summing the blocks over $w$
and multiplying on the right by $\lambda(g)\otimes1_H$ now gives the
norm-convergent expansion \eqref{eq:tree-fourier}.
\end{proof}

For the rest of the section, fix $r\in(0,1/3)$ and use the notation of Lemma~\ref{lem:tree-expansion}.
Write $[x,y]=xy-yx$ for the commutator.
By \cite[Corollary~B]{RoydorLLP}, there exist $\delta_0>0$, finite-dimensional
Hilbert spaces $H_n$ and pairs $U_n=(U_{1,n},U_{2,n})$, $V_n=(V_{1,n},V_{2,n})$
in $\mathcal U(H_n)^2$ such that $\max_{i,j\in\{1,2\}}\|[U_{i,n},V_{j,n}]\|\to0$
and the following holds for each $n$. Given a Hilbert space $E$, an isometry
$J:H_n\to E$ and pairs $(\widetilde U_1,\widetilde U_2)$,
$(\widetilde V_1,\widetilde V_2)$ in $\mathcal U(E)^2$ with
$[\widetilde U_i,\widetilde V_j]=0$ for all $i,j$, one has
\begin{equation}\label{eq:tree-walsh-gap}
 \max_{i=1,2}\big\{\|J^*\widetilde U_iJ-U_{i,n}\|,
              \|J^*\widetilde V_iJ-V_{i,n}\|\big\}>\delta_0 .
\end{equation}
On $K_n=L\otimes L\otimes H_n$, define unitary representations $A_n,B_n:\mathbb F_\infty\to\mathcal U(K_n)$
by letting $A_n(x)$ act as $\pi_{U_n}(x)$ on factors $1,3$ and $B_n(y)$ as
$\pi_{V_n}(y)$ on factors $2,3$, the other factor carrying the identity.
Explicitly, by \eqref{eq:tree-fourier}, for $x,y\in\mathbb F_\infty$,
\[
 \begin{aligned}
 A_n(x)&=\sum_{w\in\mathbb F_2}\Theta_w(x)\otimes 1_L\otimes U_n(w),\\
 B_n(y)&=\sum_{w\in\mathbb F_2}1_L\otimes\Theta_w(y)\otimes V_n(w).
 \end{aligned}
\]
Define $f_n:\mathbb F_\infty\times\mathbb F_\infty\to\mathcal U(K_n)$
by $f_n(x,y)=A_n(x)B_n(y)$.

\begin{proposition}\label{prop:robust-symbol}
The multiplicative defects
\[
 \Delta_n:=\sup_{g,h\in\mathbb F_\infty\times\mathbb F_\infty}
             \|f_n(gh)-f_n(g)f_n(h)\|
\]
tend to zero. Moreover, there exist $\varepsilon_0>0$ and $n_0\in\mathbb N$ such that for every
$n\ge n_0$, every Hilbert space $E$, every isometry $J:K_n\to E$ and every
unitary representation $\pi:\mathbb F_\infty\times\mathbb F_\infty\to\mathcal U(E)$,
\begin{equation}\label{eq:tree-intertwiner}
 \sup_{g\in\mathbb F_\infty\times\mathbb F_\infty}\|\pi(g)J-Jf_n(g)\|\ge\varepsilon_0 .
\end{equation}
\end{proposition}
\begin{proof}
Write $\Gamma=\mathbb F_\infty\times\mathbb F_\infty$. For $v\in\mathbb F_2$ put $u_{n,v}=1_L\otimes1_L\otimes U_n(v)\in\mathcal U(K_n)$
and $c_n(v)=\sup_{y\in\mathbb F_\infty}\|[u_{n,v},B_n(y)]\|$.
By \eqref{eq:tree-fourier},
$c_n(v)\le\sum_{w\in\mathbb F_2} m_w\|[U_n(v),V_n(w)]\|\to0$ for fixed $v$,
since the generators almost commute across the two pairs. As $c_n(v)\le2$,
another expansion gives
$\Delta_n\le\sup_{x,y\in\mathbb F_\infty}\|[A_n(x),B_n(y)]\|
\le\sum_{v\in\mathbb F_2}m_v c_n(v)\to0$.

If no such uniform lower bound existed, we could choose, along a subsequence,
Hilbert spaces $E_n$, isometries $J_n:K_n\to E_n$ and unitary representations
$\pi_n:\Gamma\to\mathcal U(E_n)$ with
$\eta_n=\sup_{g\in\Gamma}\|\pi_n(g)J_n-J_nf_n(g)\|\to0$. For each such $n$, define
$I:H_n\to E_n$ by $I\zeta=J_n(\delta_{e}\otimes\delta_{e}\otimes\zeta)$ for $\zeta\in H_n$. For $i=1,2$ set
\[
 Z_i=(rn)^{-1}\sum_{j=1}^n\pi_n(s_{i,j},e),\qquad
 Z_i'=(rn)^{-1}\sum_{j=1}^n\pi_n(e,s_{i,j})\quad\text{in }\mathbb B(E_n).
\]
As in \cite[Section~2.3, (6)]{PS}, the off-root vectors in \eqref{eq:tree-gen-average}
are orthogonal as $j$ varies.
Hence $\|Z_i I-IU_{i,n}\|\le(\eta_n+((1-r^2)/n)^{1/2})/r$.
Applying \eqref{eq:tree-gen-average} to the inverse generators gives the
same bound for $\|Z_i^*I-IU_{i,n}^*\|$. The corresponding estimates
hold for $Z_i'$ and $V_{i,n}$.

For $Z\in\mathbb B(E)$ on any Hilbert space $E$ define on $E\oplus E$
\[
 b(Z)=\begin{pmatrix}0&Z\\ Z^*&0\end{pmatrix},\qquad
 \mathcal V(Z)=-i\exp(i\pi b(Z)/2)b(1_E).
\]
Then $\mathcal V(Z)$ is unitary and $\mathcal V(u)=\operatorname{diag}(u,u^*)$
for $u\in\mathcal U(E)$. For $Z\in\mathbb B(E_n)$, $u\in\mathcal U(H_n)$
and $I^{(2)}=I\oplus I:H_n^{\oplus2}\to E_n^{\oplus2}$,
Duhamel's formula \cite[Corollary~III.1.7]{EngelNagel} gives
$\|\mathcal V(Z)I^{(2)}-I^{(2)}\mathcal V(u)\|\le(\pi/2)\|b(Z)I^{(2)}-I^{(2)}b(u)\|$.
Form $\mathcal V(Z_i)$ and $\mathcal V(Z_j')$ using separate $\mathbb C^2$ factors
of $E_n\otimes\mathbb C^2\otimes\mathbb C^2$. Thus $\mathcal V(Z_i)$ commutes with $\mathcal V(Z'_j)$ for all $i,j\in\{1,2\}$. Their compressions along $\zeta\mapsto I\zeta\otimes e_1\otimes e_1$,
where $e_1=(1,0)\in\mathbb C^2$, approach $U_{i,n},V_{j,n}$,
contradicting \eqref{eq:tree-walsh-gap}.
\end{proof}

For a nonnuclear $C^*$-algebra $A$, Proposition~\ref{prop:bernoulli} gives
a measure equivalence embedding of $L(\mathbb F_\infty)$ into $A^{**}$.
To use the maps $f_n$, we pull them back along a surjection
$\mathbb F_\infty\twoheadrightarrow\mathbb F_\infty\times\mathbb F_\infty$.
The following corollary shows that the obstruction persists after tensoring
with a representation weakly containing the trivial representation.

\begin{corollary}\label{cor:pullback-obstruction}
Let $\varepsilon_0$ and $n_0$ be as in Proposition~\ref{prop:robust-symbol}.
Let $\varpi:G\twoheadrightarrow\mathbb F_\infty\times\mathbb F_\infty$ be a surjective homomorphism of discrete
groups, and let $S:G\to\mathcal U(\mathcal H)$ be a unitary representation
weakly containing the trivial representation. Then for $n\ge n_0$, every unitary
representation $\pi:G\to\mathcal U(\mathcal H\otimes K_n)$ satisfies
\[
 \sup_{h\in G}\|\pi(h)-S(h)\otimes f_n(\varpi(h))\|\ge\varepsilon_0/3 .
\]
\end{corollary}
\begin{proof}
Write $\Gamma=\mathbb F_\infty\times\mathbb F_\infty$. Denote the supremum by $\delta$. Weak containment gives a character
$\chi_S$ of $C^*(S(G))$ with $\chi_S(S(h))=1$ for $h\in G$. By
\cite[Proposition~2.10.2]{Dixmier}, the representation $\chi_S\otimes\mathrm{id}$
of $C^*(S(G))\otimes_{\min}\mathbb B(K_n)$ dilates to a unital representation
$\Psi:\mathbb B(\mathcal H\otimes K_n)\to\mathbb B(\mathcal E)$ with an isometry
$J:K_n\to\mathcal E$ satisfying $\Psi(S(h)\otimes x)J=Jx$ for $x\in\mathbb B(K_n)$.
Thus $\rho=\Psi\circ\pi$ satisfies $\|\rho(h)J-Jf_n(\varpi(h))\|\le\delta$ for $h\in G$.

Let $P_0$ be the orthogonal projection onto the vectors of $\mathcal E$ fixed by
$\rho(\ker\varpi)$. For $v\in K_n$, the closed convex hull of the orbit of $Jv$
under $\ker\varpi$ contains $P_0Jv$ and lies within $\delta\|v\|$ of $Jv$,
since $f_n(e,e)=1_{K_n}$. Hence $\|(1-P_0)J\|\le\delta$. Normality of
$\ker\varpi$ gives a unitary representation $\bar\rho:\Gamma\to\mathcal U(\mathcal E)$
by $\bar\rho(\varpi(h))=\rho(h)P_0+1-P_0$. Consequently,
\[
 \varepsilon_0\le\sup_{g\in\Gamma}\|\bar\rho(g)J-Jf_n(g)\|
 \le\delta+2\|(1-P_0)J\|\le3\delta
\]
by Proposition~\ref{prop:robust-symbol}.
\end{proof}

\subsection{Measure equivalence embeddings for general von Neumann algebras}\label{sec:noninj-bernoulli}
Berendschot and Vaes \cite[Theorem~5.6]{BV} showed that $L(\mathbb F_2)$
admits a measure equivalence embedding into every nonamenable $\mathrm{II}_1$ factor.
The bidual of a nonnuclear $C^*$-algebra may have a noninjective summand of
type~III. We adapt their Bernoulli construction to obtain a measure equivalence embedding of
$L(\mathbb F_\infty)$ into any noninjective von Neumann algebra.

\begin{definition}
A \emph{measure equivalence embedding} of a von Neumann algebra $N$ into a
von Neumann algebra $M$ consists of a finite von Neumann algebra $Q$, a
projection $q\in Q\vnt M$, and a normal unital embedding
$\theta:N\to q(Q\vnt M)q$ with the following properties:
\begin{enumerate}
\item The $N$-$Q$-bimodule $qL_2(Q\vnt M)$ is coarse, meaning that the action
$(a\otimes y^{\rm op})\xi=\theta(a)\xi(y\otimes1_M)$, for $a\in N$ and $y\in Q$,
extends to a normal representation of $N\vnt Q^{\rm op}$, where $Q^{\rm op}$
is the opposite algebra of $Q$ and $1_M$ is the unit of $M$.
\item There is a conditional expectation from $q(Q\vnt M)q$ onto $\theta(N)$,
possibly nonnormal.
\end{enumerate}
\end{definition}
In the finite tracial setting the trace-preserving expectation supplies (2),
so this agrees with \cite[Lemma~5.3]{BV}.

\begin{remark}
If $N$ admits a measure equivalence embedding into $M$ and $M$ is injective,
then $N$ is injective. Indeed,
coarseness realizes $qL_2(Q\vnt M)$ inside an amplification of
$L_2(N)\otimes L_2(Q)$. Compression of $T\otimes1$ for $T\in\mathbb B(L_2(N))$
gives a unital completely positive extension of $\theta$ into the commutant
of the right $Q$-action, namely $q(Q\vnt\mathbb B(L_2(M)))q$.
If $M$ is injective, an expectation of $\mathbb B(L_2(M))$ onto $M$,
amplified on matrix entries and compressed by $q$, maps this commutant
onto $q(Q\vnt M)q$. Composing with the expectation onto $\theta(N)$ and
with $\theta^{-1}$ gives an expectation onto $N$.
\end{remark}

The preceding remark shows that injectivity passes from $M$ to $N$ under a
measure equivalence embedding of $N$ into $M$. To transfer the obstruction of
Proposition~\ref{prop:robust-symbol}, we use embeddings realized by a cocycle.
For a probability-preserving action of a countable discrete group $\Lambda$ on
a standard probability space $(X,\mu)$, our convention for a group-valued
cocycle $\alpha$ is $\alpha(gh,x)=\alpha(g,hx)\alpha(h,x)$ for all $g,h\in\Lambda$
and almost every $x\in X$.

\begin{definition}
Let $\Lambda$ be a countable discrete group and fix a measure equivalence
embedding $(Q,q,\theta)$ of $L(\Lambda)$ into $M$.
It is called a \emph{cocycle measure equivalence embedding} if the
following additional conditions hold.
\begin{enumerate}
\item $Q=D\rtimes\Lambda$, where $D=L_\infty(X,\mu)$ for a probability-preserving action
$\Lambda\curvearrowright(X,\mu)$ on a standard probability space.
\item $q=e_p:=1_Q\otimes p$ for a nonzero projection $p\in M$.
\item There is a measurable cocycle $\alpha:\Lambda\times X\to\mathcal U(pMp)$
with $\alpha(h,\cdot)$ of finite range for each $h\in\Lambda$.
For $h\in\Lambda$, let $a_h=\alpha(h,\cdot)\in D\vnt pMp$ act by multiplication.
The canonical unitaries $\lambda_h\in L(\Lambda)$ and $v_h\in Q$ satisfy
\begin{equation}\label{eq:cocycle-embedding}
 \theta(\lambda_h)=(v_h\otimes1_M)a_h\qquad(h\in\Lambda).
\end{equation}
\end{enumerate}
\end{definition}

\begin{proposition}\label{prop:bernoulli}
Let $M$ be a von Neumann algebra. The following conditions are equivalent.
\begin{enumerate}
\renewcommand{\labelenumi}{\textup{(\roman{enumi})}}
\item $M$ is noninjective.
\item $L(\mathbb F_2)$ admits a measure equivalence embedding into $M$.
\item $L(\mathbb F_\infty)$ admits a cocycle measure equivalence embedding
into $M$ over a Bernoulli shift with a standard nonatomic base.
\end{enumerate}
\end{proposition}

\begin{proof}
Given an embedding $(Q,q,\theta)$ as in~(iii), identify $\mathbb F_2$ with the
subgroup generated by two free generators of $\mathbb F_\infty$ and restrict
$\theta$ to $L(\mathbb F_2)$. The bimodule remains coarse since the normal
action restricts to $L(\mathbb F_2)\vnt Q^{\rm op}$. Composing the given
expectation onto $\theta(L(\mathbb F_\infty))$ with the trace-preserving
expectation onto $\theta(L(\mathbb F_2))$ proves~(ii). Since $L(\mathbb F_2)$
is noninjective, the remark following the first definition shows that (ii)
implies~(i).

Assume~(i). To prove~(iii), we first find a noninjective finite corner of a
semifinite subalgebra of $M$.
Choose a noninjective central summand $M_0$ of $M$ which is semifinite or
of type~III. Put $C=M_0$ in the semifinite case. In the type~III case, write
$M_0=C\rtimes_\eta\mathbb R$ by continuous decomposition, where $\eta$ is the
dual action on the semifinite core $C$. Since $M_0$ is noninjective, so is $C$
\cite[III.4.8.3 and Corollary~IV.2.2.16]{Blackadar}.

Fix a faithful normal semifinite trace on $C$. Since the finite-trace corners
of $C$ form a directed family with strongly dense union, some finite-trace
projection $q_0\in C$ has $q_0Cq_0$ noninjective
\cite[Proposition~IV.2.2.8(i)]{Blackadar}.
By \cite[Lemma~2.3]{Haagerup} there are a nonzero central projection
$p\in q_0Cq_0$ and a finitely supported probability measure $\nu$ on
$\mathcal U(pCp)$ such that, writing $\overline{pCp}$ for the conjugate
$C^*$-algebra and $\bar v$ for the element corresponding to $v$,
\[
 t_\nu=\sum_{v\in\operatorname{supp}\nu}\nu(v)v\otimes\bar v
 \in pCp\otimes_{\min}\overline{pCp},\qquad \|t_\nu\|<1/3 .
\]
We may take $\nu$ symmetric, since averaging with its image under inversion
replaces $t_\nu$ by its real part. Let $M_\nu\subseteq pCp$ be the von Neumann
algebra with unit $p$ generated by $\operatorname{supp}\nu$, with the
normalized trace $\tau$ inherited from $pCp$. Since $\tau$ is faithful
and the generating set is finite, $M_\nu$ has separable predual.

We now use $\nu$ to construct the Bernoulli cocycle that realizes the embedding.
Put $(X_0,\mu_0)=((\operatorname{supp}\nu)^2,\nu\otimes\nu)$ and let
$\mathbb F_2=\langle a,b\rangle$ act by left shift on
$(X,\mu)=(X_0^{\mathbb F_2},\mu_0^{\mathbb F_2})$.
For $h,g\in\mathbb F_2$ and $x=(x_g)_{g\in\mathbb F_2}\in X$, the shift is $(hx)_g=x_{h^{-1}g}$. The rule
$(\omega(a,x),\omega(b,x))=x_e$ defines a cocycle
$\omega:\mathbb F_2\times X\to\mathcal U(M_\nu)$ with
$\omega(gh,x)=\omega(g,hx)\omega(h,x)$. For fixed $h$ it has finite range.
Since $\|t_\nu\|<1/3$, the calculation proving (5.4) in
\cite[proof of Theorem~5.6]{BV} gives
$\sum_{h\in\mathbb F_2}|\tau(\omega(h,x))|^2<\infty$ for almost every $x\in X$.
Restrict $\omega$ to the subgroup $\Lambda\cong\mathbb F_\infty$ given by
the kernel of the homomorphism $\mathbb F_2\to\mathbb Z$ sending $a$ to $1$
and $b$ to $0$. The restricted shift has base $X_0^{\Lambda\backslash\mathbb F_2}$ with its
product measure. This is a standard nonatomic probability space because $\Lambda$
has infinite index and $\operatorname{supp}\nu$ contains at least two points. Set $Q=L_\infty(X,\mu)\rtimes\Lambda$
and $\alpha=\omega|_{\Lambda\times X}$. By \cite[Proposition~5.4]{BV},
formula~\eqref{eq:cocycle-embedding} defines a normal embedding
$\theta:L(\Lambda)\to Q\vnt M_\nu$ for which the $\theta(L(\Lambda))$-$Q$-bimodule
$L_2(Q\vnt M_\nu)$ is coarse.

We now construct the expectation from $e_p(Q\vnt M)e_p$ onto $\theta(L(\Lambda))$.
In the type~III case, averaging $\mathrm{id}_Q\otimes\widehat\eta$ on
$Q\vnt M_0\cong Q\vnt(C\rtimes_\eta\mathbb R)$ with an invariant mean gives
an expectation onto $Q\vnt C$, where $\widehat\eta$ is the dual action of $\eta$
\cite[proof of Theorem~2.1]{Haagerup}. Compression by $e_p$ gives an expectation
from $e_p(Q\vnt M)e_p$ onto $Q\vnt pCp$. In the semifinite case this last map
is the identity. Composing with the trace-preserving expectations onto $Q\vnt M_\nu$
and then onto $\theta(L(\Lambda))$ gives the required expectation.

For coarseness, the normal left action of $M_\nu$ on
$pL_2(M)$ embeds in an amplification of $L_2(M_\nu)$. Tensoring this
intertwiner by $1_{L_2(Q)}$ realizes $e_pL_2(Q\vnt M)$ as a submodule of an
amplification of the coarse $\theta(L(\Lambda))$-$Q$-bimodule $L_2(Q\vnt M_\nu)$.
\end{proof}

\subsection{A Schur multiplier invariant under right translations}\label{sec:gauge}
To use the maps $f_n$ of Proposition~\ref{prop:robust-symbol} on the group
$\Lambda\cong\mathbb F_\infty$ of the Bernoulli construction, fix a surjection
$\varpi:\Lambda\twoheadrightarrow\mathbb F_\infty\times\mathbb F_\infty$.
For each $n$, fix a unitary identification of $K_n=L\otimes L\otimes H_n$
with $\ell_2$. The following lemma uses the super-unstable maps $f_n\circ\varpi$
(from Corollary~\ref{cor:pullback-obstruction}) to construct almost multiplicative linear maps
$T_n$ that will witness instability in Section~\ref{sec:correction}.


\begin{lemma}\label{lem:block-multiplier}
Let $\mathcal H$ be a Hilbert space and let $R:\Lambda\to\mathcal U(\mathcal H)$
be a unitary representation normalizing a von Neumann algebra
$D\subseteq\mathbb B(\mathcal H)$. Assume that $D'$
contains mutually orthogonal projections $(E_j)_{j\in\Lambda}$ that sum
strongly to $1_{\mathcal H}$ and satisfy $R_hE_jR_h^*=E_{jh^{-1}}$ for $j,h\in\Lambda$.
Let $M$ be a von Neumann algebra and let $\pi_M:M\to(D\cup R(\Lambda))'$
be a normal unital representation. Put
$N=\big((D\cup R(\Lambda))\otimes1_{\ell_2}\big)'\subseteq\mathbb B(\mathcal H\otimes\ell_2)$.
Then there are normal unital $*$-homomorphisms
$\sigma_n:M\to\mathbb B(\mathcal H\otimes\ell_2)$ and normal adjoint-preserving
complete contractions $T_n:M\to N$ such that
$\|T_n-\sigma_n\|_{\rm cb}\to0$, where $\|\cdot\|_{\rm cb}$ denotes the
completely bounded norm. Consequently,
$\sup_{x,y\in M_1}\|T_n(xy)-T_n(x)T_n(y)\|\to0$.
\end{lemma}
\begin{proof}
Fix $n$. On $\mathcal H\otimes \ell_2$, define
\[
 W_n=\sum_{j\in\Lambda}E_j\otimes f_n(\varpi(j)),\qquad
 \sigma_n(t)=W_n(\pi_M(t)\otimes1_{\ell_2})W_n^*\quad(t\in M).
\]
The sum converges strongly to a unitary, so $\sigma_n$ is a normal unital
$*$-homomorphism.
For $i,j\in\Lambda$ and $t\in M$, the $(i,j)$ block of $\sigma_n(t)$ is
$E_i\pi_M(t)E_j\otimes f_n(\varpi(i))f_n(\varpi(j))^*$. To construct
$F_n:M\to\mathbb B(\mathcal H\otimes\ell_2)$, prescribe its blocks by replacing
the second factor by $k_n(i,j)=f_n(\varpi(ij^{-1}))$. The two unitary factors
differ in norm by at most $\Delta_n$. To estimate the change in cb-norm, write $\varpi(j)=(x_j,y_j)\in\mathbb F_\infty\times\mathbb F_\infty$
and put $a_j=A_n(x_j)$ and $b_j=B_n(y_j)$ in $\mathcal U(\ell_2)$.
The prescribed $(i,j)$ block of $F_n(t)$ and the $(i,j)$ block of $\sigma_n(t)$
have the common first tensor factor $E_i\pi_M(t)E_j$. Their respective second factors are
\[
 k_n(i,j)=a_i a_j^* b_i b_j^*,
 \qquad
 f_n(\varpi(i))f_n(\varpi(j))^*
 =a_i b_i b_j^* a_j^*.
\]
Subtracting the second coefficient from the first gives $a_i[a_j^*,b_i b_j^*]$.

For $v\in\mathbb F_2$ put $C_{v,j}=\Theta_v(x_j^{-1})\otimes1_L\otimes1_{H_n}$
on $\ell_2\cong L\otimes L\otimes H_n$. By \eqref{eq:tree-fourier},
$a_j^*=\sum_v u_{n,v}C_{v,j}$, with $u_{n,v}$ and $c_n(v)$ as in the proof of Proposition~\ref{prop:robust-symbol}.
Each $C_{v,j}$ commutes with every $b_i$, so
\[
 a_i[a_j^*,b_i b_j^*]
 =\sum_v\bigl(a_i[u_{n,v},b_i]\,b_j^*C_{v,j}
             +a_i b_i\,[u_{n,v},b_j^*]C_{v,j}\bigr).
\]
A block multiplier with coefficients $X_iY_j$ for bounded families $(X_i)_{i\in\Lambda},(Y_j)_{j\in\Lambda}$ in $\mathbb B(\ell_2)$
acts by left and right multiplication by the corresponding diagonal operators,
with cb-norm at most $\sup_i\|X_i\|\sup_j\|Y_j\|$.
For the first term, take $X_i=a_i[u_{n,v},b_i]$ and $Y_j=b_j^*C_{v,j}$.
Since $a_i$ and $b_j$ are unitary,
\[
 \|X_i\|=\|[u_{n,v},b_i]\|\le c_n(v),\qquad
 \|Y_j\|=\|C_{v,j}\|=\|\Theta_v(x_j^{-1})\|\le m_v.
\]
Thus the corresponding multiplier has cb-norm at most $c_n(v)m_v$.
The same bound holds for the second term since $\|a_i b_i\|=1$ and
$\|[u_{n,v},b_j^*]\|=\|[u_{n,v},b_j]\|$.
Since $c_n(v)\le2$ and $\sum_v m_v<\infty$, the series of normal block
multipliers converges absolutely in cb-norm for each $n$. Adding its sum
to $\sigma_n$ gives a normal map $F_n$ with the prescribed blocks.
Since $c_n(v)\to0$ for each $v$, we obtain
$\|F_n-\sigma_n\|_{\rm cb}\le2\sum_v c_n(v)m_v\to0$ as $n\to\infty$.
Every block commutes with $D\otimes1_{\ell_2}$, and
$k_n(ih^{-1},jh^{-1})=k_n(i,j)$ gives commutation with $R_h\otimes1_{\ell_2}$.
Hence $F_n(M)\subset N$. Since $k_n(j,j)=1_{\ell_2}$, $F_n$ is unital.
Averaging $F_n$ with $t\mapsto F_n(t^*)^*$ and dividing by the
resulting cb-norm, which tends to one, gives $T_n$. Since $T_n$ and
$\sigma_n$ are contractive and $\sigma_n$ is multiplicative, the defect on
$M_1$ is at most $3\|T_n-\sigma_n\|$.
\end{proof}

\subsection{Proof of the converse implication of Theorem~\ref{thm:nuclearity}}\label{sec:correction}
\begin{proof}
Let $A$ be a nonnuclear $C^*$-algebra and put $M=A^{**}$. Since $M$ is
noninjective, Proposition~\ref{prop:bernoulli} gives a measure equivalence
embedding $(Q,e_p,\theta)$ of $L(\Lambda)$ into $M$ realized by a Bernoulli
cocycle $\alpha$, where $\Lambda\cong\mathbb F_\infty$, $Q=D\rtimes\Lambda$,
$D=L_\infty(X,\mu)$ and $e_p=1_Q\otimes p$ for a nonzero projection $p\in M$.
We use the coarse bimodule to construct the projections permuted by $R$
as required in Lemma~\ref{lem:block-multiplier}. We show that a sufficiently close
$*$-homomorphic correction of $T_n$ into the target commutant would yield a
unitary representation of $\Lambda$ uniformly close to
$h\mapsto S_h\otimes f_n(\varpi(h))$, where $S$ is a unitary representation
of $\Lambda$ weakly containing the trivial representation.
Corollary~\ref{cor:pullback-obstruction} rules this out for all
sufficiently large $n$.

We first construct a representation implementing the shift whose cocycle twist
weakly contains the trivial representation of $\Lambda$.
Put $B=Q\vnt M$, $\mathcal H_0=L_2(B)e_p$, and $\theta_h=\theta(\lambda_h)$
for $h\in\Lambda$. Let $Q$ and $M$ act on $\mathcal H_0$ on the left,
with $\pi_M$ denoting the $M$-action. Define unitary representations
$R,S:\Lambda\to\mathcal U(\mathcal H_0)$ by
\[
 R_h\xi=(v_h\otimes1_M)\xi\theta_h^*,\qquad
 S_h\xi=\bigl(\theta_h+v_h\otimes(1_M-p)\bigr)\xi\theta_h^* .
\]
Here $\theta_h$ is unitary in $e_pBe_p$ and the left factor of $S_h$ is the
direct sum of $\theta_h$ and $v_h\otimes(1_M-p)$. The action $R$ commutes with
$\pi_M(M)$ and implements the shift on $D$, while $S_h\xi=\theta_h\xi\theta_h^*$
on $L_2(e_pBe_p)$.

Choose a conditional expectation $E:e_pBe_p\to P=\theta(L(\Lambda))$ supplied
by Proposition~\ref{prop:bernoulli}, and let $\tau_P$ be the normalized trace
on $P$. The state $\tau_P\circ E$ is
invariant under $\operatorname{Ad}\theta_h$ for every $h\in\Lambda$.
The restriction of $S$ to $L_2(e_pBe_p)$ is the standard implementation of
this action. Thus \cite[Theorem~5.3]{ADConvolutors} gives $1_\Lambda\prec S$, where
$1_\Lambda$ is the trivial representation of $\Lambda$.

The conjugate of the coarse bimodule $\,{}_P(e_pL_2(B))_Q$ is $\,{}_Q(\mathcal H_0)_P$.
Thus $(y\otimes\lambda_h)\xi=y\xi\theta_h^*$ for $y\in Q$, $h\in\Lambda$,
defines a normal action of $Q\vnt L(\Lambda)$. Restricting along the
trace-preserving embedding of $Q$ given by $d\mapsto d\otimes1$ for $d\in D$
and $v_h\mapsto v_h\otimes\lambda_h$ for $h\in\Lambda$ gives the normal
representation $(D,R)$. Since the Bernoulli shift
is free and ergodic, $Q$ is a factor. After amplification, $(D,R)$ acts by
left multiplication on the first factor of $\mathcal H=L_2(Q)\otimes\mathcal K$
for an infinite-dimensional Hilbert space $\mathcal K$ \cite[5.3.1 and 5.3.8]{Dixmier}.
We keep the same notation for the amplified actions. In
$L_2(Q)=\ell_2(\Lambda,L_2(X,\mu))$, projection onto coordinate $j^{-1}$,
tensored with $1_{\mathcal K}$, gives $E_j\in D'\subset\mathbb B(L_2(Q)\otimes\mathcal K)$. These projections sum to $1$
and satisfy $R_hE_jR_h^*=E_{jh^{-1}}$ for $j,h\in\Lambda$.

Lemma~\ref{lem:block-multiplier} now gives the normal adjoint-preserving complete
contractions $T_n:M\to N$ with vanishing multiplicative defect, where
\[
 N=\big((D\cup R(\Lambda))\otimes1_{\ell_2}\big)'
 \cong Q^{\rm op}\vnt\mathbb B(\mathcal K\otimes\ell_2)
\]
is a semifinite factor. The unitaries $W_n\in\mathcal U(\mathcal H\otimes\ell_2)$
from its proof give homomorphisms $\sigma_n:M\to\mathbb B(\mathcal H\otimes\ell_2)$
by $\sigma_n(t)=W_n(\pi_M(t)\otimes1_{\ell_2})W_n^*$, with
$\|T_n-\sigma_n\|_{\rm cb}\to0$.

To bound $\|\rho-\sigma_n\|$ from below for a normal unital $*$-homomorphism
$\rho:M\to N$, we substitute $\rho$ into the cocycle.
For $h\in\Lambda$, write $d_{h,u}=1_{\{x\in X:\alpha(h,x)=u\}}\in D$,
where $u$ ranges over the finite image of $\alpha(h,\cdot)$. By
\eqref{eq:cocycle-embedding}, $S_h=R_h\sum_u d_{h,u}\pi_M(u+1_M-p)$.
Substituting $\rho$ in the same formula gives
\[
 \beta_\rho(h)=(R_h\otimes1_{\ell_2})\sum_u(d_{h,u}\otimes1_{\ell_2})\rho(u+1_M-p).
\]
Since $\rho(M)$ commutes with both $D\otimes1_{\ell_2}$ and $R_h\otimes1_{\ell_2}$,
the cocycle identity makes $\beta_\rho:\Lambda\to\mathcal U(\mathcal H\otimes\ell_2)$
a unitary representation. Recall from Proposition~\ref{prop:robust-symbol}
that $\Delta_n$ denotes the multiplicative defect of $f_n$ and that $\Delta_n\to0$.
With $\varepsilon_0$ and $n_0$ as in that proposition, we claim that for $n\ge n_0$,
\[
 \frac{\varepsilon_0}{3}
 \le \sup_{h\in\Lambda}\|W_n^*\beta_\rho(h)W_n-S_h\otimes f_n(\varpi(h))\|
 \le \|\rho-\sigma_n\|+\Delta_n .
\]
Since $1_\Lambda\prec S$, the lower bound follows from
Corollary~\ref{cor:pullback-obstruction} applied to $h\mapsto W_n^*\beta_\rho(h)W_n$.
For the upper bound, $W_n$ commutes with $D\otimes1_{\ell_2}$, so both
$\rho(M)$ and $\sigma_n(M)$ commute with the orthogonal projections
$d_{h,u}\otimes1_{\ell_2}$. Replacing $\rho$ by $\sigma_n$ in the sum costs at
most $\|\rho-\sigma_n\|$. Conjugation by $W_n^*$ then turns the sum into
$(R_h^*S_h)\otimes1_{\ell_2}$. On $E_j\mathcal H\otimes\ell_2$,
$W_n^*(R_h\otimes1_{\ell_2})W_n$ acts as
$R_h\otimes f_n(\varpi(jh^{-1}))^*f_n(\varpi(j))$, within $\Delta_n$ of
$R_h\otimes f_n(\varpi(h))$ since $\varpi(jh^{-1})\varpi(h)=\varpi(j)$.
The map $j\mapsto jh^{-1}$ permutes the blocks, giving the upper bound.

For nonunital $\rho$, $\|\rho-\sigma_n\|\ge\|1-\rho(1_M)\|=1$.
Since $\Delta_n\to0$ and $\|T_n-\sigma_n\|\to0$, the distance from $T_n$ to the
normal $*$-homomorphisms $M\to N$ stays bounded away from zero.

We finally restrict $T_n$ to $A$.
Each $*$-homomorphism $\psi:A\to N$ extends to a normal
$*$-homomorphism $\rho:M\to N$, and weak$^*$ density of $A_1$ in $M_1$ gives
$\|T_n|_A-\psi\|=\|T_n-\rho\|$. Thus the restrictions $T_n|_A:A\to N$ witness instability.
\end{proof}

\begin{remark}
Retain the notation of the proof and suppose that $A$ is separable. Then
$M$ is countably generated. Before amplifying, restrict
to the subspace of $\mathcal H_0$ generated by a sequence of almost invariant
unit vectors for $S$ under the left $Q$- and $M$-actions and the right
$P$-action. This subspace is separable, reduces the actions and still has
$1_\Lambda\prec S$, so we may take $\mathcal K=\ell_2$. Identifying the
nonatomic Bernoulli base with the circle with Haar measure gives
$Q\cong L(\mathbb Z\wr\Lambda)$ by Fourier transform. Group inversion
identifies $Q^{\rm op}$ with $Q$, hence $N\cong N_0$.
\end{remark}

\textbf{AI statement.} We used ChatGPT Astra to develop the technical arguments
in the proofs. We first treated the case of group $C^*$-algebras and then asked
ChatGPT to extend the argument to general $C^*$-algebras using measure
equivalence embeddings.

\end{document}